\documentclass[11pt,a4paper]{article}
\usepackage[T1]{fontenc}
\usepackage[utf8]{inputenc}
\usepackage{lmodern}
\usepackage{amsmath,amssymb,amsthm,mathtools}
\usepackage[margin=30mm]{geometry}
\usepackage{microtype}
\usepackage{enumitem}
\usepackage{tikz}
\usepackage[hidelinks]{hyperref}
\usepackage{bookmark}
\hypersetup{
 pdftitle={Homotopy Types and Lipschitz Distances of Gromov--Hausdorff Clouds},
 pdfkeywords={Gromov--Hausdorff distance, metric clouds, ultrametric spaces, homotopy type, Lipschitz distance},
 pdfauthor={Ivan N. Mikhailov, Alexey V. Naianzin, Boris A. Nesterov}
}
\numberwithin{equation}{section}
\newtheorem{maintheorem}{Theorem}

\newtheorem*{recalledtheorem}{Theorem~\ref{\resultkey}}
\NewDocumentEnvironment{mainresult}{m +b}{%
  \expandafter\gdef\csname statement@#1\endcsname{#2}%
  \begin{maintheorem}\label{#1}#2\end{maintheorem}%
}{}
\newcommand{\recallresult}[1]{%
  \begingroup
  \def\resultkey{#1}%
  \begin{recalledtheorem}\csname statement@#1\endcsname\end{recalledtheorem}%
  \endgroup
}
\newtheorem{theorem}{Theorem}[section]
\newtheorem{proposition}[theorem]{Proposition}
\newtheorem{lemma}[theorem]{Lemma}
\newtheorem{corollary}[theorem]{Corollary}
\theoremstyle{definition}
\newtheorem{definition}[theorem]{Definition}
\theoremstyle{remark}
\newtheorem{question}[theorem]{Question}
\newcommand{\GH}{d_{GH}}
\newcommand{\LG}{d_L}
\newcommand{\sys}{\operatorname{sys}}
\newcommand{\diamsys}{\operatorname{sys}_{\mathrm{diam}}}
\newcommand{\phase}{\operatorname{ph}}
\newcommand{\pr}{\operatorname{pr}}
\newcommand{\sep}{\operatorname{sep}}
\newcommand{\C}[1]{[#1]}
\newcommand{\Z}{\mathbb Z}
\newcommand{\R}{\mathbb R}
\newcommand{\T}{\mathbb T}
\newcommand{\id}{\operatorname{id}}
\newcommand{\dis}{\operatorname{dis}}
\newcommand{\diam}{\operatorname{diam}}
\newcommand{\dil}{\operatorname{dil}}
\setlist[enumerate]{label=\textup{(\roman*)},leftmargin=*}
\title{Homotopy Types and Lipschitz Distances\\of Gromov--Hausdorff Clouds}
\author{%
 Ivan N. Mikhailov\textsuperscript{1},
 Alexey V. Naianzin\textsuperscript{2},\\
 Boris A. Nesterov\textsuperscript{1}\\[6pt]
 \small\textsuperscript{1}Faculty of Mechanics and Mathematics,\\
 \small Lomonosov Moscow State University, Moscow, Russia\\[3pt]
 \small\textsuperscript{2}V. A. Trapeznikov Institute of Control Sciences,\\
 \small Russian Academy of Sciences, Moscow, Russia
}
\date{}

\begin{document}
\maketitle

\begin{abstract}
The Gromov--Hausdorff cloud $\C{X}$ consists of the metric spaces at
finite Gromov--Hausdorff distance from $X$, with spaces at distance
zero identified. We construct a metric space $U$ whose cloud has the
homotopy type of a circle. An isometrically embedded circle of
circumference $1/2$ realizes this equivalence. The image of every noncontractible loop in $\C{U}$ has diameter
at least $1/4$, and the embedded circle attains this bound.

More generally, let $X$ be an unbounded metric space in which every
bounded subset is finite. Suppose that for some $o\in X$ we have
$d(x,y)=\max\{d(o,x),d(o,y)\}$ whenever $x\ne y$. Then $\C{X}$ is
contractible if and only if the gaps between successive distances
from $o$ are unbounded. If the gaps are bounded, $\C{X}$ has the
homotopy type of a circle.

We exhibit pairs of distinct Gromov--Hausdorff clouds at every
prescribed finite Lipschitz distance, including zero. In each pair,
no positive rescaling of a space in one cloud belongs to the other.
\end{abstract}


\section{Introduction}
The Gromov--Hausdorff (GH) distance between metric spaces can be
infinite, and it can vanish between nonisometric spaces.

\begin{definition}\label{def:cloud}
The \emph{Gromov--Hausdorff cloud} $\C{X}$ of a metric space $X$
consists of all metric spaces at finite GH distance from $X$
\cite{bogaty-tuzhilin,clouds}. We identify spaces at GH distance
zero and equip $\C{X}$ with the induced metric.
\end{definition}

Although clouds are proper classes, we use the usual
$\varepsilon$--$\delta$ definition of continuity with respect
to the GH metric. In particular, homotopies are required to be
jointly continuous in both variables. We discuss the
set-theoretic conventions in Section~\ref{sec:conventions}.

The bounded metric spaces form a single cloud. Multiplying all
distances by $t$ and letting $t$ decrease from $1$ to $0$ contracts
this cloud to the one-point space.
For unbounded spaces, rescaling can take a space out of its cloud.
For example, doubling the Euclidean metric on
$\{3^n:n\ge1\}\subset\R$ puts the resulting space at infinite GH
distance from the original one \cite[Example~4.3]{bogaty-tuzhilin}.

Gromov considered the isometry classes of noncompact spaces at finite
GH distance from a fixed space $X_0$, giving $\R^n$ as an example.
He wrote, ``Such moduli spaces are also complete and contractible''
\cite[p.~78]{gromov}. Bogatyi and Tuzhilin proved that every cloud is complete
\cite[Theorem~2.1]{bogaty-tuzhilin}. The cloud of $\R^n$ is indeed
contractible. More generally, the cloud of every normed space strongly
deformation retracts onto the point represented by that space
\cite[Theorem~1]{normed-cloud}. Another family of contractible
clouds was found by Bogatyi \cite{sparse}.

The general contractibility assertion is false. We construct a space
$U$ whose cloud has the homotopy type of a circle. Our construction
also gives a noncontractible loop in Gromov's space of isometry
classes (Corollary~\ref{cor:gromov-moduli}).

\begin{definition}\label{def:height-space}
Let $I$ be a nonempty set of labels and let $h:I\to[0,\infty)$.
We denote by $V(h)$ the following metric space.
Its underlying set is the quotient of $I$ in which two distinct
labels $i$ and $j$ are identified if and only if $h(i)=h(j)=0$.
The \emph{height} of the point represented by $i$ is $h(i)$.
The distance between two distinct points is the larger of their
heights. The point of height zero, if it exists, is called the
\emph{root}.
\end{definition}

When there is a root, the height of each point is its distance from
the root. In any triple of distinct points, the two distances from
a point of greatest height are equal and at least as large as the
third distance. Thus $V(h)$ is an ultrametric space.

\begin{definition}\label{def:height-sequence}
A \emph{height sequence} is a nondecreasing function
$a:\Z\to[0,\infty)$ that vanishes sufficiently far to the left and
tends to infinity to the right. We write $a_j=a(j)$ and call the
differences $a_{j+1}-a_j$ the \emph{gaps} of $a$.
\end{definition}

Indexing by $\Z$ allows us to shift a sequence in either direction.
When we specify a sequence by its positive entries $a_1,a_2,\ldots$,
we put $a_j=0$ for $j\le0$.

Take $U=V(a)$ with $a_j=j$ for $j\ge1$. Identifying each point
with its height realizes $U$ on $\{0,1,2,\ldots\}$ with
$d_U(m,n)=\max\{m,n\}$ for $m\ne n$.

\begin{figure}[htbp]
\centering
\begin{tikzpicture}[x=5.0cm,y=0.56cm,font=\small]
  \foreach \heightvalue in {1,2,3} {
    \draw[black!45,densely dotted] (0,\heightvalue) -- (1,\heightvalue);
    \node[left=3pt] at (0,\heightvalue) {$\heightvalue$};
  }
  \node[left=3pt] at (0,0) {$0$};
  \node[above] at (0,3.35) {height};
  \foreach \timepos/\timelabel in {0/0,0.5/{1/2},1/1} {
    \draw[black!35,thin] (\timepos,0) -- (\timepos,3.22);
    \node[below=4pt] at (\timepos,0) {$t=\timelabel$};
  }
  \draw[semithick] (0,0) -- (1,0) node[right=4pt] {root};
  \foreach \pointlabel in {0,1,2} {
    \draw[semithick] (0,\pointlabel) -- (1,{\pointlabel+1}) node[right=4pt] {label $\pointlabel$};
    \foreach \timevalue in {0,0.5,1} {
      \fill (\timevalue,{\pointlabel+\timevalue}) circle[radius=1.5pt];
    }
  }
  \foreach \timevalue in {0,0.5,1} {\fill (\timevalue,0) circle[radius=1.5pt];}
\end{tikzpicture}
\caption{The root and the first three moving points of $U_t$.
For $n=0,1,2$, the line labeled $n$ shows the height $n+t$.
At $t=0$ label $0$ represents the root. At $t=1$ each of the three
points has reached the height where the next one began.}
\label{fig:height-loop}
\end{figure}
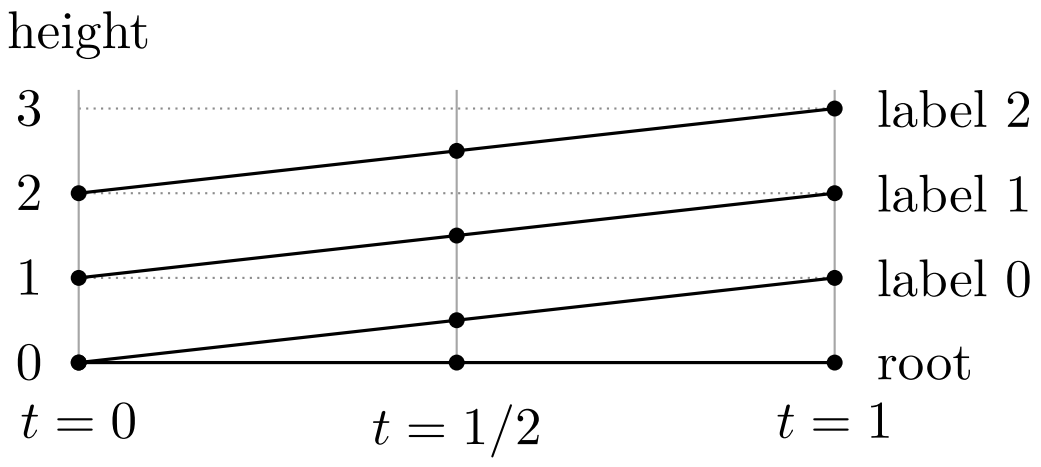

Write $r_+=\max\{r,0\}$ for the positive part of $r\in\R$.
To construct a loop through $U$, let $h_t(n)=(n+t)_+$ for $n\in\Z$
and $t\in\R$, and put $U_t=V(h_t)$. Thus $U_0=U$.
As $t$ increases from $0$ to $1$, the point with label $0$
leaves the root and each point with label $n\ge1$ moves from height
$n$ to height $n+1$ (Figure~\ref{fig:height-loop}). Since
$h_{t+1}(n)=h_t(n+1)$, shifting the labels gives an isometry
between $U_{t+1}$ and $U_t$ for every $t$.

Let $\T=\R/\Z$ and write $\bar t$ for the class of $t$ modulo one.
Give $\T$ the metric $\rho(\bar s,\bar t)=\tfrac12\min_{k\in\Z}|s-t-k|$,
so that its circumference is $1/2$.

\begin{mainresult}{thm:homotopy}
The map $\iota:\T\to\C{U}$ given by $\iota(\bar t)=U_t$ is an
isometric embedding. There is a $1$-Lipschitz map
$\phase:\C{U}\to\T$ such that $\phase\circ\iota=\id_\T$ and
$\iota\circ\phase\simeq\id_{\C{U}}$. In particular,
$\pi_1(\C{U},U)\cong\Z$.
\end{mainresult}

In $U_t$ the distance from a point of positive height to its
nearest neighbor equals its height. Any one of these distances
determines $t$ modulo one. In an arbitrary $Y\in\C{U}$, we look for
bounded subsets whose distances to their complements are large
compared with their diameters. We use these distances to recover
a parameter modulo one, the phase $\phase(Y)$.

\begin{mainresult}{thm:criterion}
Let $a$ be a height sequence. The cloud $\C{V(a)}$ is contractible
if and only if
\[
 \sup_{j\in\Z}(a_{j+1}-a_j)=+\infty.
\]
If this supremum is finite, $\C{V(a)}$ has the homotopy type
of a circle.
\end{mainresult}

We next use the phase map to study open balls and loops in $\C{U}$.
For $r>0$, let $B_r(Y)$ denote the open GH ball of radius $r$
about $Y$.

\begin{mainresult}{thm:uniform-local}
For every $Y\in\C{U}$ the inclusion $B_{1/4}(Y)\hookrightarrow\C{U}$
is null-homotopic. The radius $1/4$ is the largest for which this
holds at every center.
Every noncontractible loop in $\C{U}$ has length at least $1/2$
and its image has diameter at least $1/4$. The loop $\iota$ attains
both bounds.
\end{mainresult}

The question of whether two clouds can be at finite positive
Lipschitz distance was raised in
\cite{mikhailov-lipschitz}.
The length bound in Theorem~\ref{thm:uniform-local} gives an
affirmative answer. 
The \emph{Lipschitz distance} between two clouds $M$ and $P$ is
\[
 \LG(M,P)=\inf_f\ln\max\{\dil(f),\dil(f^{-1})\},
\]
where the infimum is taken over all bi-Lipschitz bijections
$f:M\to P$ and $\dil(f)$ denotes the Lipschitz constant of $f$.

Write $\lambda X$ for $X$ with all distances multiplied by
$\lambda>0$. Examples in which every nontrivial rescaling lies at
infinite GH distance from the original space were constructed in
\cite{trivial-stabilizer}. The space $U$ has this property as well.

\begin{mainresult}{thm:lipschitz}
For every $\lambda>0$,
\[
 \LG\bigl(\C{U},\C{\lambda U}\bigr)=|\ln\lambda|.
\]
If $\lambda\ne1$, then $U$ and $\lambda U$ are at infinite GH distance.
\end{mainresult}

In Theorem~\ref{thm:lipschitz}, the Lipschitz distance vanishes
only when the two clouds coincide. We now show that distinct
clouds can also have Lipschitz distance zero.

Let $W=V(w)$, where $w_j=j+\ln(1+j)$ for $j\ge1$.

\begin{mainresult}{thm:logarithmic}
The clouds $\C{U}$ and $\C{W}$ satisfy
\[
 \LG(\C{U},\C{W})=0,
 \qquad
 \GH(\lambda U,W)=\infty
 \quad\text{for every }\lambda>0.
\]
\end{mainresult}
It follows that $\LG(\C{\lambda U},\C{W})=|\ln\lambda|$ for every
$\lambda>0$. Moreover, no positive rescaling of a space in
$\C{\lambda U}$ belongs to $\C{W}$. Thus every finite Lipschitz
distance occurs between clouds unrelated by rescaling
(Corollary~\ref{cor:log-model-type}).

\paragraph{Structure of the paper.} After fixing conventions in Section~\ref{sec:conventions}, we prove
Theorem~\ref{thm:homotopy} and the bounded-gap case of
Theorem~\ref{thm:criterion} in Section~\ref{sec:homotopy}.
Section~\ref{sec:unbounded-gaps} completes the proof of the criterion.
We prove Theorems~\ref{thm:uniform-local} and~\ref{thm:lipschitz} in
Section~\ref{sec:lipschitz} and Theorem~\ref{thm:logarithmic} in
Section~\ref{sec:logarithmic}.

\section{Metric conventions and cloud notation}\label{sec:conventions}
All metric spaces are nonempty and all logarithms are natural.

For nonempty subsets $A$ and $B$ of a metric space $Z$, denote
by $d_H^Z(A,B)$ their Hausdorff distance, possibly infinite.

\begin{definition}\label{def:gh-distance}
The \emph{Gromov--Hausdorff distance} between metric spaces
$X$ and $Y$ is defined by
\[
 \GH(X,Y)=\inf_{Z,f,g} d_H^Z\bigl(f(X),g(Y)\bigr),
\]
where the infimum is taken over all metric spaces $Z$ and all
isometric embeddings $f:X\to Z$ and $g:Y\to Z$
\cite[Section~7.3]{bbi}.
\end{definition}

We use the unpointed GH distance even when the spaces have
distinguished roots.

\begin{definition}\label{def:correspondence}
A \emph{correspondence} between two sets $X$ and $Y$ is a relation
$Q\subseteq X\times Y$ whose two coordinate projections are surjective.
If $X$ and $Y$ carry metrics or pseudometrics, the \emph{distortion}
of $Q$ is
\[
 \dis Q=\sup\bigl\{|d_X(x,x')-d_Y(y,y')|:
                    (x,y),(x',y')\in Q\bigr\}.
\]
\end{definition}

A correspondence can be viewed as a surjective multivalued map from
$X$ to $Y$. We write $Q(x)=\{y\in Y:(x,y)\in Q\}$ for the image of
$x$ and $Q(A)$ for the union of the images of all $x\in A$. We use
the same convention for the inverse relation $Q^{-1}$.

For arbitrary metric spaces $X$ and $Y$, the correspondence formula
\cite[Theorem~7.3.25]{bbi} gives
\begin{equation}\label{eq:gh}
 \GH(X,Y)=\frac12\inf_Q\dis Q,
\end{equation}
where the infimum runs over all correspondences between $X$ and $Y$.

For a pseudometric $d$ on $S$, write $(S,d)_0$ for the quotient
obtained by identifying points at distance zero, equipped with
the induced metric. A correspondence between two pseudometric spaces
induces a correspondence of the same distortion between their metric
quotients by sending each pair to the pair of its classes.

\paragraph{Classes and continuity.}
Let $\mathcal{GH}_0$ denote the class of metric spaces with spaces
at zero GH distance identified. We use $Y$ both for a metric space
and for the point it represents in $\mathcal{GH}_0$. Thus $Y\in\C{X}$
means that $\GH(X,Y)<\infty$. By the triangle inequality, this is
equivalent to $\C{X}=\C{Y}$. We call $\C{X}$ the \emph{full cloud}
when distinguishing it from one of its subclasses.

A full cloud is a proper class \cite[Theorem~1]{nesterov}.
In von Neumann--Bernays--G\"odel set theory, only sets can be
elements of a class. We therefore represent each point of
$\mathcal{GH}_0$ by a set. Let $\kappa_Y$ be the least cardinality
of a metric space at zero GH distance from $Y$. The point $Y$
is represented by the set of all metrics $d$ on $\kappa_Y$
such that $\GH((\kappa_Y,d),Y)=0$.

A \emph{metric class} is a class equipped with a metric. For maps
between metric or pseudometric classes we use the usual
$\varepsilon$--$\delta$ definition of continuity. This definition agrees with the one given in terms of
filtrations by sets \cite[Theorem~17]{bogaty-tuzhilin-continuous}. A homotopy between
two maps $f,g:M\to P$ is a continuous map $H:M\times[0,1]\to P$ with
$H(\cdot,0)=f$ and $H(\cdot,1)=g$. We give the product the sum metric.
A loop is a continuous map from the circle $S^1$. It is
\emph{essential} if it is not homotopic to a constant loop.

\section{Homotopy type for bounded gaps}
\label{sec:homotopy}

\subsection{GH distance in terms of heights}

We first compute the GH distance between $V(f)$ and $V(g)$ for
arbitrary height sequences $f$ and $g$ (Definitions~\ref{def:height-space}
and~\ref{def:height-sequence}). This gives the isometric embedding
in Theorem~\ref{thm:homotopy}. The same formula will apply to
unbounded gaps in Section~\ref{sec:unbounded-gaps}.

A space $V(h)$ with a root is isometric to $V(f)$ for some height
sequence $f$ if and only if it is unbounded and every bounded
subset is finite. Indeed, the positive entries of a height sequence
tend to infinity, so every ball about the root is finite and the
space is unbounded. Every bounded subset lies in such a ball.
Conversely, enumerate the points other than the root in nondecreasing
order of height, counting equal heights with multiplicity. This is
possible because the balls about the root are finite. The heights
of these points tend to infinity and hence form the positive entries
of a height sequence $f$. Matching the roots and the corresponding
points gives the required isometry.

For a function $h:I\to[0,\infty)$ on a nonempty set $I$, let
$\pr_h:I\to V(h)$ send each label to the point it represents.
For two such functions $f,g$ on the same set, write
$\|f-g\|_\infty=\sup_{i\in I}|f(i)-g(i)|$, allowing the value
$+\infty$. Pairing equal labels gives a correspondence
$\{(\pr_f(i),\pr_g(i)):i\in I\}$ between $V(f)$ and $V(g)$.
For distinct labels $i,j$, the distance error satisfies
\begin{equation}\label{eq:max-error}
 |\max\{f(i),f(j)\}-\max\{g(i),g(j)\}|
 \le \max\{|f(i)-g(i)|,|f(j)-g(j)|\}.
\end{equation}
 Thus the distortion is at most
$\|f-g\|_\infty$, and \eqref{eq:gh} gives
\begin{equation}\label{eq:heights}
 2\GH(V(f),V(g))\le\|f-g\|_\infty .
\end{equation}

For a height sequence $g$ and $k\in\Z$, define the shift $S^kg$
by $(S^kg)(j)=g(j+k)$. Shifting a sequence relabels the points of the
space and preserves its isometry class. For height sequences $f,g$,
we will show that replacing $g$ by a suitable shift gives equality
in \eqref{eq:heights}. We first compare the heights in finite spaces.

\begin{lemma}\label{lem:finite-heights}
Let $X$ and $Y$ be finite spaces of the form $V(h)$, each with a
root. List their positive heights from largest to smallest, with
multiplicities, and pad both lists with zeros to obtain $(u_i)_{i\ge1}$
and $(v_i)_{i\ge1}$. If there is a
correspondence of distortion at most $\delta$ between $X$ and $Y$,
then $|u_i-v_i|\le\delta$ for every $i$.
\end{lemma}
\begin{proof}
For $t\ge0$, let $N_X(t)$ and $N_Y(t)$ count the points of height
greater than $t$ in $X$ and $Y$, respectively. The largest number of
points in $X$ at pairwise distances greater than $t$ is $1+N_X(t)$.
Indeed, the root and all points above height $t$ have this property,
and at most one point of height at most $t$ can occur in such a set.
The same holds for $Y$.

For the root and each point of $X$ above height $t+\delta$,
choose one point in its image under the correspondence. The resulting
$1+N_X(t+\delta)$ points of $Y$ have pairwise distances greater
than $t$. Hence $N_X(t+\delta)\le N_Y(t)$.
At $t=v_i$ this gives $N_X(v_i+\delta)\le i-1$, so
$u_i\le v_i+\delta$. Interchanging $X$ and $Y$ gives the other
inequality.
\end{proof}

\begin{proposition}
For any two height sequences $f,g$,
\begin{equation}\label{eq:sequence-distance}
 2\GH(V(f),V(g))=\min_{k\in\Z}\|f-S^kg\|_\infty .
\end{equation}
\end{proposition}
\begin{proof}
Applying \eqref{eq:heights} to $f$ and each shift of $g$ gives the
upper bound.

Conversely, let $Q$ be a correspondence of finite distortion $\delta$
between $V(f)$ and $V(g)$. Shift both sequences so that their last zero
is at $0$. Enumerate the pairs of $Q$, which is countable. Let $Q_n$
consist of the first $n$ pairs together with two fixed pairs, one
meeting each root. The projections $X_n\subseteq V(f)$ and
$Y_n\subseteq V(g)$ of $Q_n$ are finite and contain the respective
roots. Each is of the form $V(h)$, with one label for each point and
its original height. The relation $Q_n$ is a correspondence between
them of distortion at most $\delta$.

Let $m_n$ and $m_n'$ be the numbers of points other than the root in
$X_n$ and $Y_n$, respectively. List their positive heights in
nondecreasing order as $f_n(i)$ and $g_n(i)$, extending both sequences
by zeros for $i\le0$. Lemma~\ref{lem:finite-heights} shows that
matching the heights from largest to smallest gives an error of at
most $\delta$. In our indexing the last entries have indices $m_n$
and $m_n'$. Thus, with $\ell_n=m_n'-m_n$,
\[
 |f_n(i)-g_n(i+\ell_n)|\le\delta\qquad(i\le m_n).
\]
If $\ell_n>0$, set $i=0$ to obtain $g_n(\ell_n)\le\delta$. Thus
$\ell_n$ is at most the number of positive entries of $g$ in
$(0,\delta]$. If $\ell_n<0$, setting $i=-\ell_n$ gives the
corresponding bound on $-\ell_n$ in terms of $f$. Both counts are
finite, so there is a subsequence along which $\ell_n$ has a single
value $\ell$.

For each fixed $i>0$, the entry $f_n(i)$ stabilizes at $f(i)$ once
$X_n$ contains all points of height at most $f(i)$, including those
of equal height. This happens at a finite stage. The same holds for
$g_n$, and the entries at nonpositive indices are all zero. Passing
to the subsequence now gives $\|f-S^\ell g\|_\infty\le\delta$.
Undoing the initial relabeling changes only the value of the shift.

Taking the infimum over correspondences proves equality with the
infimum over shifts, including the case of infinite GH distance.
With both last zeros at $0$, $\|f-S^kg\|_\infty$ for $k>0$ is at least
$g(k)$ by evaluation at $0$, and for $k<0$ it is at least $f(-k)$
by evaluation at $-k$. This lower bound tends to infinity as
$|k|\to\infty$, so every finite infimum is attained.
\end{proof}

In particular, $V(f)$ and $V(g)$ belong to the same cloud if and
only if some shift of $g$ is at finite uniform distance from $f$.

For the sequences $h_t(n)=(n+t)_+$ defining $U_t$, we have
$S^kh_t=h_{t+k}$. For any $s,t\in\R$ we have
$|h_s(n)-h_t(n)|\le|s-t|$, with equality for all sufficiently
large $n$. Thus $\|h_s-h_t\|_\infty=|s-t|$.
By \eqref{eq:sequence-distance},
\begin{equation}\label{eq:circle-exact}
 \GH(U_s,U_t)=\tfrac12\min_{k\in\Z}|s-t-k| .
\end{equation}
It follows that $\iota(\bar t)=U_t$ defines an isometric embedding
of $(\T,\rho)$ into $\C{U}$.

\subsection{Compressing clusters to points}
\label{sec:bounded-recovery}

\begin{definition}\label{def:sequence-subspace}
For a height sequence $a$, let $\mathcal R_a$ be the subspace
of $\C{V(a)}$ consisting of all points represented by $V(f)$ for
some height sequence $f$.
\end{definition}

When the gaps of $a$ are bounded, we will construct a homotopy
inverse to the inclusion $\jmath_a:\mathcal R_a\hookrightarrow\C{V(a)}$
by partitioning each $Y\in\C{V(a)}$ into bounded sets and
collapsing each part to a point.

\paragraph{Notation.}
Throughout this subsection and the next, we assume that the gaps
of $a$ are bounded and denote their supremum by $G_a$.
Shifting the indices if necessary, we assume that $a_0=0<a_1$.
Denote the root of $V(a)$ by $o$ and its remaining points by
$x_j=\pr_a(j)$, $j\ge1$. Thus the height of $x_j$ is $a_j$.

Fix a metric space $Y$ at finite GH distance from $V(a)$.
Let $Q\subseteq V(a)\times Y$ be a correspondence of finite
distortion $\delta$. For each $j\ge1$, the set $Q(x_j)$ has
diameter at most $\delta$, and the distance from any of its
points to any point outside $Q(x_j)$ is at least $a_j-\delta$.
Indeed, the distance from $x_j$ to any other point of $V(a)$
is at least $a_j$.

\begin{definition}\label{def:separation}
The \emph{separation} of a nonempty proper subset $A$ of a metric
space $Y$ is its distance to its complement,
\[
 \sep_Y(A)=\inf\{d_Y(x,y):x\in A,\ y\in Y\setminus A\}.
\]
A correspondence $R\subseteq Y\times Z$ \emph{matches} $A$ with
$B\subseteq Z$ if $R(A)=B$ and $R^{-1}(B)=A$.
\end{definition}

We also write $\sep_d(A)$ when we need to specify the metric $d$.
We say that $A$ separates two points if it contains exactly one of them.

Let $R\subseteq Y\times Z$ be a correspondence of finite distortion $\delta$.
If $\sep_Y(A)>\delta$, then $R$ matches $A$ with $R(A)$. Indeed,
if $R(x)$ and $R(y)$ met for $x\in A$ and $y\notin A$, we would
have $d_Y(x,y)\le\delta$.

Suppose now that $R$ matches $A$ with $B$.
For $x\in A$ and $y\notin A$, take $z\in R(x)$ and $w\in R(y)$.
Then $z\in B$ and $w\notin B$, whence
$\sep_Z(B)\le d_Z(z,w)\le d_Y(x,y)+\delta$. Taking the infimum
gives $\sep_Z(B)\le\sep_Y(A)+\delta$. For $z,z'\in B$, choosing
preimages in $A$ gives $d_Z(z,z')\le\diam A+\delta$. Applying both
inequalities to $R^{-1}$ gives, for bounded $A$,
\begin{equation}\label{eq:cut}
 |\sep_Z(B)-\sep_Y(A)|\le\delta,\qquad |\diam B-\diam A|\le\delta .
\end{equation}

Suppose $J\subset V(a)$ has diameter at most $r$ and contains at
least two points. Each point of $J$ then has height at most $r$,
since its distance to any other point of $J$ is at least its height.
The first height above $r$ is at most $r+G_a$. A point at that height
lies outside $J$ and is within $r+G_a$ of every point of $J$. Thus
$\sep_{V(a)}(J)\le r+G_a$. The root alone also satisfies this bound,
since its separation is $a_1\le G_a$. Thus only the singletons
$\{x_j\}$, $j\ge1$, can have separation greater than $r+G_a$ among
sets of diameter at most $r$.

\begin{lemma}\label{lem:single-point}
Let $Q\subseteq V(a)\times Y$ be a correspondence of distortion
$\delta<\eta<\infty$. If a nonempty bounded proper subset $B$ of $Y$
satisfies
\begin{equation}\label{eq:single-point}
 \sep_Y(B)>\diam B+2\eta+G_a,
\end{equation}
then $Q$ matches some $\{x_j\}$ with $B$. In particular,
$\diam B\le\delta$ and $|\sep_Y(B)-a_j|\le\delta$.
\end{lemma}
\begin{proof}
The inequality $\sep_Y(B)>\delta$ ensures that $B$ is matched
with its full preimage $J=Q^{-1}(B)$. By \eqref{eq:cut},
$\diam J\le\diam B+\delta$ and
$\sep_{V(a)}(J)\ge\sep_Y(B)-\delta>\diam B+\eta+G_a$.
Since $\diam J\le\diam B+\eta$, the preceding bound excludes both
a set of at least two points and the root alone. Thus $J=\{x_j\}$ for some
$j\ge1$. Its diameter is zero and its separation is $a_j$, so
\eqref{eq:cut} gives the two estimates for $B$.
\end{proof}

For each $Y\in\C{V(a)}$ we use the thresholds
\begin{equation}\label{eq:cluster-thresholds}
 \eta_Y=1+2\GH(Y,V(a)),\qquad \tau_Y=3\eta_Y+G_a.
\end{equation}

\begin{definition}\label{def:cluster}
For thresholds $0<\eta_Y<\tau_Y$, a \emph{cluster} in $Y$
is a nonempty proper subset $A$ with $\diam A\le\eta_Y$ and
$\sep_Y(A)>\tau_Y$. Write $A_0$ for the set of points of $Y$
that belong to no cluster.
\end{definition}

With the thresholds in \eqref{eq:cluster-thresholds}, every cluster
satisfies \eqref{eq:single-point} for $\eta=\eta_Y$, since
$\diam A+2\eta_Y+G_a\le\tau_Y$.

\begin{lemma}\label{lem:cluster-structure}
Let $Q\subseteq V(a)\times Y$ be a correspondence of distortion
$\delta<\eta_Y$. For each cluster $A$, $Q$ matches $\{x_j\}$ with $A$
for some $j\ge1$, and $|\sep_Y(A)-a_j|\le\delta$.
Every $x_j$ with $a_j>\tau_Y+\eta_Y$ has a cluster as its image
under $Q$. The clusters and the nonempty bounded set $A_0$ form
a partition of $Y$.
\end{lemma}
\begin{proof}
The first assertion follows from Lemma~\ref{lem:single-point}.
If $a_j>\tau_Y+\eta_Y$, then $Q$ matches $\{x_j\}$ with $Q(x_j)$.
By \eqref{eq:cut} its image has diameter at most $\delta$ and
separation at least $a_j-\delta>\tau_Y$. Thus $Q(x_j)$ is a cluster.

If $y\in A\cap B$ for two clusters, choose $v\in Q^{-1}(y)$.
Then $Q^{-1}(A)=Q^{-1}(B)=\{v\}$, whence $A=Q(v)=B$. The image
$Q(o)$ lies in $A_0$, so $A_0$ is nonempty. Every point of
$Q^{-1}(A_0)$ has height at most $\tau_Y+\eta_Y$. For $y,y'\in A_0$,
take $v\in Q^{-1}(y)$ and $v'\in Q^{-1}(y')$. Then
$d_Y(y,y')\le d_{V(a)}(v,v')+\delta\le \tau_Y+\eta_Y+\delta$.
\end{proof}

Fix $Q$ as in Lemma~\ref{lem:cluster-structure}. Each cluster is
$Q(x_i)$ for a unique $i\ge1$, and all but finitely many $i$ occur.
For these $i$ the separation of $Q(x_i)$ differs from $a_i$ by less
than $\eta_Y$.
Thus there are infinitely many clusters, but only finitely many with
separation below any given bound.

\begin{definition}\label{def:compression}
List the clusters of $Y$ as $A_1,A_2,\ldots$ in nondecreasing order
of separation, breaking ties arbitrarily. Write $\sigma_j(Y)$ for
the separation of $A_j$. Give $A_j$ the \emph{height}
$f_Y(j)=\sigma_j(Y)-\tau_Y$ for $j\ge1$, and give $A_0$ height zero.
As usual, put $f_Y(j)=0$ for $j\le0$.

To interpolate between $Y$ and $V(f_Y)$, pull the metric of $V(f_Y)$
back to $Y$ by sending every $y\in A_j$ to $\pr_{f_Y}(j)$, for
$j\ge0$. Denote the resulting pseudometric by $r_Y$. For $0\le s\le1$,
the \emph{compression} of $Y$ at time $s$ is
\begin{equation}\label{eq:theta}
 \Theta_s(Y)=\bigl(Y,(1-s)d_Y+s r_Y\bigr)_0 .
\end{equation}
\end{definition}

The separations tend to infinity, and subtracting the common threshold
preserves their order. Thus $f_Y$ is a height sequence. The value
$r_Y(y,y')$ is the greatest height of a cluster separating $y$ and
$y'$, or zero if there is none. Thus both $f_Y$ and $r_Y$ are
independent of how ties are broken. At time zero we recover $Y$.
At time one each part collapses to a point, giving a space isometric
to $V(f_Y)$.

For example, take $a_j=j$ for $j\ge1$ and $Y=U$. Then $\eta_U=1$
and $\tau_U=4$.
By Lemma~\ref{lem:cluster-structure} applied to the identity
correspondence, every cluster is a singleton $\{n\}$ with $n\ge1$.
Its separation is $n$, so the clusters are precisely the singletons
with $n\ge5$. Compression sends $0,1,2,3,4$ to the root and each
$n\ge5$ to a point of height $n-4$. Thus $\Theta_1(U)$ is isometric to $U$.

\begin{lemma}[Compression bound]\label{lem:compression}
For every $Y\in\C{V(a)}$ and $y,y'\in Y$,
\begin{equation}\label{eq:compression}
 0\le d_Y(y,y')-r_Y(y,y')\le \tau_Y+2\eta_Y .
\end{equation}
In particular, $\Theta_s(Y)$ belongs to $\C{V(a)}$ for every
$s\in[0,1]$.
\end{lemma}
\begin{proof}
Choose $Q$ as in Lemma~\ref{lem:cluster-structure}, with
$\delta=\dis Q<\eta_Y$. Take $(v,y),(v',y')\in Q$. Let $\alpha$
and $\alpha'$ be the heights of the parts containing $y$ and $y'$,
respectively. If $y$ belongs to a cluster $A$, then $Q(v)=A$ and
$|\sep_Y(A)-d_{V(a)}(o,v)|\le\delta$, so
$|\alpha-d_{V(a)}(o,v)|\le\tau_Y+\delta$.
If $y\in A_0$, then $\alpha=0$ and $d_{V(a)}(o,v)\le\tau_Y+\eta_Y$. Thus
the height changes by at most $\tau_Y+\eta_Y$ in either case, and
the same holds for $v'$ and $y'$.

If $v=v'$, the points $y,y'$ lie in the same part, since $Q(v)$
equals any cluster it meets. In this case $d_{V(a)}(v,v')$ and
$r_Y(y,y')$ both vanish. If $v\ne v'$, the only part that can meet
both $Q(v)$ and $Q(v')$ is $A_0$, of height zero. It follows that
$r_Y(y,y')=\max\{\alpha,\alpha'\}$. By \eqref{eq:max-error}, this
differs from $d_{V(a)}(v,v')$ by at most $\tau_Y+\eta_Y$. Adding
the distortion of $Q$ gives
\[
 |d_Y(y,y')-r_Y(y,y')|\le\delta+\tau_Y+\eta_Y<\tau_Y+2\eta_Y .
\]
If a cluster $A$ separates $y$ and $y'$, its height is less than
$\sep_Y(A)\le d_Y(y,y')$. Hence $r_Y\le d_Y$. The map sending $y$
to its class in $\Theta_s(Y)$ has distortion at most
$s(\tau_Y+2\eta_Y)$, proving the last assertion.
\end{proof}

The order of the clusters by separation can differ from the order
of the corresponding points $x_i$ by height. Suppose
two nondecreasing sequences $(u_j)_{j\ge1}$ and $(v_j)_{j\ge1}$ admit a
pairing in which each entry occurs once and paired values differ
by at most $b$. Then
\begin{equation}\label{eq:sorting}
 |u_j-v_j|\le b\qquad(j\ge1).
\end{equation}
Indeed, the $j$ entries paired with $u_1,\ldots,u_j$ are at most
$u_j+b$, so $v_j\le u_j+b$. Interchanging the sequences gives $u_j\le v_j+b$.

For a correspondence $Q$ between $V(a)$ and $Y$ with $\dis Q<\eta_Y$,
let $k_Q$ count the positive-height points $x_i$ for which $Q(x_i)$
is not a cluster. Delete their entries from $a$ and pair each remaining
positive entry $a_i$ with $\sep_Y(Q(x_i))$. This gives a bijection
with error at most $\eta_Y$. Each deletion lowers all subsequent indices
by one, so \eqref{eq:sorting} gives
\begin{equation}\label{eq:cluster-order}
 |\sigma_j(Y)-a_{j+k_Q}|\le \eta_Y\qquad\text{for all sufficiently large }j .
\end{equation}

\subsection{Continuity of the compression}

To compare $r_Y$ and $r_Z$ along a correspondence $R$ between
$Y$ and $Z$, consider a cluster $A$ of $Y$. If $R$ matches $A$ with
a cluster $B$ of $Z$, then for $(x,z),(y,w)\in R$, $A$ separates
$x$ and $y$ exactly when $B$ separates $z$ and $w$. We call a cluster
in either space \emph{unmatched} if $R$ does not match it with a
cluster in the other space.

\begin{lemma}\label{lem:stable-clusters}
Let $R$ be a correspondence of distortion $\delta<\infty$ between
$Y,Z\in\C{V(a)}$. Matched clusters differ in separation by at most
$\delta$ and in height by at most $4\delta$. Each cluster of height
greater than $4\delta$ in either space is matched by $R$ with a
cluster in the other.
\end{lemma}
\begin{proof}
The triangle inequality gives $|\eta_Y-\eta_Z|\le 2\GH(Y,Z)\le\delta$.
By \eqref{eq:cluster-thresholds}, $|\tau_Y-\tau_Z|\le3\delta$.
For matched clusters, \eqref{eq:cut} bounds the difference in
separations by $\delta$.
Subtracting the thresholds gives the bound on heights.

Let $A$ be a cluster in $Y$ of height greater than $4\delta$.
Since $\sep_Y(A)>\delta$, its image $B=R(A)$ has full preimage $A$.
By \eqref{eq:cut},
$\sep_Z(B)\ge\sep_Y(A)-\delta>\tau_Y+3\delta\ge \tau_Z$.
The same comparison gives only $\diam B\le\eta_Y+\delta$, which
can exceed $\eta_Z$. To obtain the required diameter bound, we
apply Lemma~\ref{lem:single-point} in $Z$. Indeed,
\[
 \diam B+2\eta_Z+G_a
 \le (\eta_Y+\delta)+2(\eta_Y+\delta)+G_a
 =\tau_Y+3\delta<\sep_Z(B).
\]
Choose a correspondence between $V(a)$ and $Z$ of distortion
less than $\eta_Z$. The lemma gives $\diam B<\eta_Z$, so $B$ is
a cluster. The inverse correspondence gives the assertion for
clusters in $Z$.
\end{proof}

\begin{proposition}[Reduction to height sequences]\label{prop:compression-equivalence}
The endpoint of compression induces a map
$\Phi:\C{V(a)}\to\mathcal R_a$ sending $Y$ to $V(f_Y)$. This map is
a homotopy inverse to the inclusion $\jmath_a$. The homotopy $\Theta$
of \eqref{eq:theta} joins the identity to $\jmath_a\circ\Phi$ and
takes $\mathcal R_a$ into itself at every time. For all
$Y,Z\in\C{V(a)}$ and $s,t\in[0,1]$ we have
\begin{equation}\label{eq:theta-continuity}
 \GH(\Theta_s(Y),\Theta_t(Z))
 \le (1+3s)\GH(Y,Z)+\tfrac12(\tau_Z+2\eta_Z)|s-t|.
\end{equation}
\end{proposition}
\begin{proof}
Let $R\subseteq Y\times Z$ be a correspondence of finite distortion
$\delta$. For $(x,z),(y,w)\in R$, consider a cluster separating
$x$ and $y$. If it has a match, that match separates $z$ and $w$, so
by Lemma~\ref{lem:stable-clusters} the original cluster has height
at most $r_Z(z,w)+4\delta$. If it has no match, its height is at most
$4\delta$. Taking the maximum and interchanging the two spaces gives
$|r_Y(x,y)-r_Z(z,w)|\le 4\delta$.

Write $d_s^Y=(1-s)d_Y+s r_Y$. For the same two pairs in $R$,
\[
 |d_s^Y(x,y)-d_s^Z(z,w)|
 \le (1-s)\delta+4s\delta=(1+3s)\delta.
\]
By \eqref{eq:compression},
\[
 |d_s^Z(z,w)-d_t^Z(z,w)|
 = |s-t|\bigl(d_Z(z,w)-r_Z(z,w)\bigr)
 \le |s-t|(\tau_Z+2\eta_Z).
\]
By Section~\ref{sec:conventions}, the correspondence induced by $R$
on the metric quotients $\Theta_s(Y)$ and $\Theta_t(Z)$ has distortion
at most $(1+3s)\delta+(\tau_Z+2\eta_Z)|s-t|$.
Taking half the infimum over $R$ proves \eqref{eq:theta-continuity}.
At $s=t$, spaces at zero GH distance have images at zero GH distance,
so each $\Theta_s$ is well defined on the cloud. Since $1+3s\le4$,
the right-hand side of \eqref{eq:theta-continuity} tends to zero as
$(Y,s)\to(Z,t)$, proving joint continuity.

It remains to show that $\Theta_s$ takes $\mathcal R_a$ into itself.
Choose a representative $Y=V(b)$ of a point in $\mathcal R_a$ and shift
$b$ so that $\|a-b\|_\infty=2\GH(V(a),Y)<\eta_Y$,
using \eqref{eq:sequence-distance}. The correspondence
$Q=\{(\pr_a(j),\pr_b(j)):j\in\Z\}$ has distortion less than $\eta_Y$
by \eqref{eq:max-error}, and $Q(x_j)=\{\pr_b(j)\}$ for $j\ge1$. By
Lemma~\ref{lem:cluster-structure} every cluster is therefore a
singleton. The roots are paired, so a cluster cannot contain the
root of $Y$. For each $y\in Y$ other than the root, $\sep_Y(\{y\})$ is
the height of $y$. Thus the clusters are precisely the singletons
$\{y\}$ for which the height of $y$ exceeds $\tau_Y$.

It follows that compression changes each height $b(j)$ to
$(b(j)-\tau_Y)_+$. Both sequences are nondecreasing, so on any pair of
distinct labels the larger index realizes the maximum in each.
Consequently
\[
 \Theta_s(V(b))\cong V\bigl(j\mapsto(1-s)b(j)+s(b(j)-\tau_Y)_+\bigr).
\]
The interpolated heights again form a height sequence, so
$\Theta_s(V(b))\in\mathcal R_a$. Hence $\Theta$ gives
$\id_{\C{V(a)}}\simeq \jmath_a\circ \Phi$, and its restriction to $\mathcal R_a$ gives
$\id_{\mathcal R_a}\simeq \Phi\circ\jmath_a$.
\end{proof}

\subsection{A retraction onto the circle}

We now specialize to $a_j=j$ for $j\ge1$, so $V(a)=U$. To construct
a left inverse to $\iota$ on all of $\C{U}$, we must recover
$\bar t$ from $U_t$. By the proof of Proposition~\ref{prop:compression-equivalence},
the cluster separations in $U_t$ are precisely its positive heights
above $\tau_{U_t}$. They are all congruent to $t$ modulo one.
Subtracting the threshold can change this residue, so we use the
separations themselves.

For arbitrary $Y\in\C{U}$, \eqref{eq:cluster-order} shows that the
deviations $\sigma_j(Y)-j$ are bounded. They need not converge. Take
$Y=V(b)$ with $b_j=j+(-1)^j/4$ for $j\ge1$. Then $Y\in\C{U}$ by
\eqref{eq:heights}. If $m$ positive heights are at most $\tau_Y$,
then $\sigma_j(Y)=b_{j+m}$, so the deviations alternate between
$m-1/4$ and $m+1/4$.

\begin{definition}\label{def:phase}
For a metric space $Y$ at finite GH distance from $U$, put
\[
 L_Y=\liminf_{j\to\infty}\bigl(\sigma_j(Y)-j\bigr).
\]
The \emph{phase} $\phase(Y)$ is the class of $L_Y$ in $\T$.
\end{definition}

Deleting $m$ entries from the separation sequence changes its $j$th
entry to $\sigma_{j+m}(Y)$ for all sufficiently large $j$. This
adds $m$ to the lower limit and leaves the phase unchanged.

We will interpolate between $f_Y$ and $h_{L_Y}$ to join $V(f_Y)$
to the circle. To compare two such interpolations we need a single
shift that aligns the sequences at both ends.

\begin{lemma}[A common shift]\label{lem:common-shift}
For every correspondence of finite distortion $\delta$ between
$Y,Z\in\C{U}$, there is an integer $k$ such that
\[
 |L_Y-L_Z-k|\le\delta,\qquad
 \|f_Y-S^k f_Z\|_\infty\le4\delta .
\]
\end{lemma}
\begin{proof}
Let $n_Y$ and $n_Z$ denote the numbers of unmatched clusters in $Y$ and $Z$,
respectively. Every unmatched cluster has height at most
$4\delta$ by Lemma~\ref{lem:stable-clusters}, and the cluster
heights tend to infinity. Thus both counts are finite.
Put $k=n_Z-n_Y$.

Delete the separations of the unmatched clusters from each sequence. The
remaining clusters are paired by the correspondence, with separation
error at most $\delta$. By \eqref{eq:sorting} the same bound holds
in nondecreasing order. For all sufficiently large $j$ this gives
\[
 |\sigma_{j+n_Y}(Y)-\sigma_{j+n_Z}(Z)|\le\delta .
\]
Subtract $j+n_Y$ from both entries and take lower limits. The
second entry becomes $\sigma_{j+n_Z}(Z)-(j+n_Z)+k$, so the lower
limits are $L_Y$ and $L_Z+k$. Hence $|L_Y-L_Z-k|\le\delta$.

To compare the compressed heights at every index, adjoin $n_Z$ zeros
to the positive entries of $f_Y$ and $n_Y$ zeros to those of $f_Z$.
Pair the height of each unmatched cluster with an added zero in the
other sequence. All paired heights now differ by at most $4\delta$,
and sorting preserves this bound. In the sorted sequences, position $j+n_Z=j+k+n_Y$
compares $f_Y(j)$ with $f_Z(j+k)$ whenever $j+n_Z\ge1$. For
$j+n_Z\le0$ both are zero.
\end{proof}

\recallresult{thm:homotopy}
\begin{proof}
Formula~\eqref{eq:circle-exact} proves that $\iota$ is an isometric
embedding. We show that the phase in Definition~\ref{def:phase}
gives the required map.
For $Y,Z\in\C{U}$, let $R$ be a correspondence of finite distortion
between them. By Lemma~\ref{lem:common-shift} there is an integer $k$
such that
\[
 2\rho(\phase(Y),\phase(Z))\le |L_Y-L_Z-k|\le\dis R .
\]
Taking the infimum over $R$ gives $\rho(\phase(Y),\phase(Z))\le\GH(Y,Z)$.
In particular, $\phase$ takes the same value on representatives at zero
GH distance and defines a $1$-Lipschitz map on the cloud.

The cluster separations of $U_t$ form an arithmetic progression
with common difference one and first term congruent to $t$ modulo
one. Hence $L_{U_t}=\sigma_1(U_t)-1$ and $\phase(U_t)=\bar t$.
This proves $\phase\circ\iota=\id_\T$.

Compression carries $Y$ to $V(f_Y)$. For $0\le s\le1$, interpolate
between the sequences defining $V(f_Y)$ and $U_{L_Y}=\iota(\phase(Y))$
by setting
\[
 \Psi_s(Y)=V\bigl((1-s)f_Y+s h_{L_Y}\bigr).
\]
Fix a correspondence between $Y$ and $Z$ of finite distortion
$\delta$. The shift $k$ from Lemma~\ref{lem:common-shift} aligns both
endpoints of the interpolation. Indeed, since $r\mapsto r_+$ is
$1$-Lipschitz,
\[
 \|h_{L_Y}-S^k h_{L_Z}\|_\infty\le|L_Y-L_Z-k|\le\delta.
\]
Thus the shifted interpolated sequences differ by at most
$(1-s)4\delta+s\delta=(4-3s)\delta$. At a fixed $Z$, the quantity
$\|f_Z-h_{L_Z}\|_\infty$ is finite. Indeed, by
\eqref{eq:cluster-order} both sequences differ from $j$ by a bounded
amount for large $j$, and both vanish far to the left. Applying
\eqref{eq:heights} first at time $s$ and then at $Z$ gives
\[
 \GH(\Psi_s(Y),\Psi_t(Z))
 \le(4-3s)\GH(Y,Z)+\tfrac12\|f_Z-h_{L_Z}\|_\infty|s-t|.
\]
In the first term we have taken the infimum over correspondences.
The estimate gives joint continuity and shows that each $\Psi_s$
descends to the zero-distance quotient. The path stays at finite
distance from $\Psi_0(Y)=V(f_Y)$ and hence lies in $\C{U}$.
Concatenating $\Theta$ with $\Psi$ now gives
\[
 \id_{\C{U}}=\Theta_0\simeq\Theta_1=\Psi_0\simeq\Psi_1=\iota\circ\phase .
\]
By the bound on $\Psi_s$ and \eqref{eq:theta-continuity}, both homotopies
are $4$-Lipschitz at each fixed time. Since $\iota$ is a homotopy equivalence and $\iota(\bar 0)=U$,
every loop based at $U$ is homotopic relative to the basepoint
to exactly one of the loops $t\mapsto U_{nt}$, $n\in\Z$.
Thus $\pi_1(\C{U},U)\cong\Z$.
\end{proof}

The retraction $\iota\circ\phase$ fixes the circle pointwise, but
the homotopy can move a circle point before returning it. For
example, the cluster separations in $U$ are $5,6,\ldots$, so
$f_U(j)=j_+$ and $L_U=4$. Thus $\phase(U)=\bar 0$.
In $\Psi_{1/2}(U)$ the label $-3$ has height $1/2$, while every
positive height in $U$ is at least $1$. Formula~\eqref{eq:sequence-distance}
gives $\GH(\Psi_{1/2}(U),U)>0$.

Gromov's formulation distinguishes isometry classes even when their
GH distance is zero.

\begin{corollary}\label{cor:gromov-moduli}
The moduli space of isometry classes of noncompact metric spaces at
finite GH distance from $U$, with its GH pseudometric topology, is
not contractible.
\end{corollary}
\begin{proof}
Denote this class by $\mathcal I_U$. For a space $Y$ of cardinality
$\kappa$, we represent its isometry class by the set of all metrics
$d$ on $\kappa$ for which $(\kappa,d)$ is isometric to $Y$.
The projection $\pi_{\mathrm{GH}}:\mathcal I_U\to\C{U}$ sends
the isometry class of $Y$ to the point represented by $Y$ in
$\C{U}$ and preserves GH distances.

Each $U_t$ is unbounded, hence noncompact, and the shift of labels
gives an isometry $U_{t+1}\to U_t$. Thus the map
$\widetilde\iota:\T\to\mathcal I_U$ sending $\bar t$ to the isometry
class of $U_t$ is well defined. By \eqref{eq:circle-exact} it is an
isometric embedding. Since $\pi_{\mathrm{GH}}\circ\widetilde\iota=\iota$,
Theorem~\ref{thm:homotopy} gives
$\phase\circ\pi_{\mathrm{GH}}\circ\widetilde\iota=\id_\T$. A contraction of
$\mathcal I_U$ would contract $\widetilde\iota$ and hence, after
composition with $\phase\circ\pi_{\mathrm{GH}}$, the identity of the circle.
\end{proof}

A metric space is \emph{proper} if every closed ball is compact.
Every $U_t$ is ultrametric and its closed balls are finite, so it is proper.
The subclasses of $\C{U}$ admitting a proper representative, an
ultrametric representative, or a representative with both properties
all contain $\iota(\T)$. On each subclass,
$\iota\circ\phase$ restricts to a $1$-Lipschitz retraction onto the
circle. The same holds for the corresponding subclasses of
$\mathcal I_U$ with the retraction
$\widetilde\iota\circ\phase\circ\pi_{\mathrm{GH}}$. In particular,
each of these subclasses is noncontractible.

\subsection{The circle for bounded gaps}
We return to an arbitrary height sequence $a$. The next two facts
hold whether or not its gaps are bounded.

\begin{definition}\label{def:sequence-space}
Let $E_a$ be the space of height sequences $f$ for which
$\|f-a\|_\infty<\infty$, equipped with the uniform metric.
\end{definition}

The space $E_a$ is convex. Indeed, for $f,g\in E_a$ and $0\le s\le1$,
the convex combination $(1-s)f+sg$ is a height sequence and differs
from $a$ by at most $(1-s)\|f-a\|_\infty+s\|g-a\|_\infty$.

By \eqref{eq:heights}, each $f\in E_a$ determines a point $V(f)$
of $\mathcal R_a$. The map $V:E_a\to\mathcal R_a$ is onto. Indeed,
given $V(b)\in\mathcal R_a$, formula~\eqref{eq:sequence-distance} yields
a shift of $b$ at finite uniform distance from $a$. This shift belongs
to $E_a$ and represents the same point as $b$.

\begin{lemma}\label{lem:bounded-gaps}
If the gaps of a height sequence $a$ are bounded, then
$\C{V(a)}$ has the homotopy type of a circle.
\end{lemma}
\begin{proof}
By Proposition~\ref{prop:compression-equivalence}, it suffices to
determine the homotopy type of $\mathcal R_a$. Let $G_a$ be the
supremum of the gaps.
Since $\|S^ka-a\|_\infty\le |k|G_a$, every $S^k$ maps $E_a$ to
itself. By \eqref{eq:sequence-distance}, $V(f)$ and $V(g)$ represent
the same point precisely when $f=S^kg$ for some $k$. Moreover, $V$
is $1/2$-Lipschitz, and if $\GH(V(f),V(g))<r/2$, some shift of $g$
lies in the open ball of radius $r$ about $f$ in $E_a$. Thus $V$
maps this ball onto the open ball of radius $r/2$ about $V(f)$ in
$\mathcal R_a$. In particular, $V$ is an open quotient map.

Extend $a$ linearly between consecutive integers. For each $t\in\R$,
let $a^t$ be the sequence given by $a^t(j)=a(j+t)$. The slopes of the
extension lie in $[0,G_a]$, so $\|a^t-a^{t'}\|_\infty\le G_a|t-t'|$
and $a^t\in E_a$. Since $a^{t+1}=Sa^t$, the assignment
$c(\bar t)=V(a^t)$ defines a continuous map $c:\T\to\mathcal R_a$.

To construct a left inverse to $c$, we seek a continuous
function $\xi:E_a\to\R$ such that $\xi(a^t)=t$ and
$\xi(Sf)=\xi(f)+1$. The second condition ensures that the class of
$\xi(f)$ modulo one depends only on $V(f)$.

Choose $j_0$ with $0<a_{j_0}<a_{j_0+1}$ and put $u=a_{j_0}$,
$v=a_{j_0+1}$. As $t$ runs from $0$ to $1$, the entry $a^t(j_0)$
moves linearly from $u$ to $v$. No other entry enters $(u,v)$.
Let $\chi(x)$ be the fraction of $[u,v]$ lying below $x$. Thus
$\chi$ is zero on $[0,u]$, one on $[v,\infty)$ and affine on $[u,v]$.
For $f\in E_a$ put
\[
 \xi(f)=\sum_{j\in\Z}\bigl(\chi(f(j))-\chi(a_j)\bigr).
\]
The sum is locally finite. Fix $f\in E_a$ and choose
$M<N$ so that $f(j)=a_j=0$ for $j\le M$ and
$\min\{f(j),a_j\}\ge v+u/2$ for $j\ge N$. If
$\|g-f\|_\infty<u/2$, the summands for $\xi(g)$ vanish outside
$M<j<N$. Thus $\xi$ is continuous. Summing the successive
differences of $\chi(f(j))$ gives
\[
 \xi(Sf)-\xi(f)
 =\sum_j\bigl(\chi(f(j+1))-\chi(f(j))\bigr)=1 .
\]
Since $V$ is a quotient map, $p(V(f))=\overline{\xi(f)}$
defines a continuous map $p:\mathcal R_a\to\T$.

For $0\le t\le1$, only the summand with $j=j_0$ can be nonzero in
$\xi(a^t)$. Its value is $\chi((1-t)u+tv)-\chi(u)=t$. The relations
$a^{t+1}=Sa^t$ and $\xi(Sf)=\xi(f)+1$ extend this equality to every
$t\in\R$. In particular, $p\circ c=\id_\T$.

For $f\in E_a$ and $0\le s\le1$, put
\[
 H(V(f),s)=V\bigl((1-s)f+s a^{\xi(f)}\bigr).
\]
Replacing $f$ by $Sf$ shifts the interpolated sequence by one, since
$a^{\xi(Sf)}=Sa^{\xi(f)}$. Thus $H$ is well defined. The interpolated
sequence belongs to $E_a$ and depends continuously on $(f,s)$ in the
uniform metric. Since $V\times\id_{[0,1]}$ is an open quotient map,
$H$ is continuous. At $s=0$ it is the identity, and at $s=1$ it sends
$V(f)$ to $c(p(V(f)))$. For $f=a^t$ the two endpoints of the
interpolation agree because $\xi(a^t)=t$. Thus $H$ is a strong
deformation retraction of $\mathcal R_a$ onto $c(\T)$.

Composing this equivalence with the one in
Proposition~\ref{prop:compression-equivalence}, we obtain a homotopy
equivalence $\jmath_a\circ c:\T\to\C{V(a)}$ with homotopy inverse
$p\circ\Phi$.
\end{proof}

The diameter bound in Theorem~\ref{thm:uniform-local} does not extend
to all height sequences with bounded gaps.

\begin{corollary}\label{cor:small-loops}
For the positive heights $a_j=\sqrt j$, the cloud $\C{V(a)}$ has the homotopy
type of a circle and contains essential loops of arbitrarily small
diameter.
\end{corollary}
\begin{proof}
The gaps of $a$ are bounded, so Lemma~\ref{lem:bounded-gaps}
gives the homotopy type. For each integer $N\ge1$, define $b$ by
its positive entries $b_j=\sqrt{N+j}-\sqrt N$. Since
$0\le a_j-b_j\le\sqrt N$, the sequence $b$ belongs to $E_a$. For
$j\ge0$, the gap
$b_{j+1}-b_j=1/(\sqrt{N+j+1}+\sqrt{N+j})$ is at most $1/(2\sqrt N)$.
Extend $b$ linearly between integers and put $b^t(j)=b(j+t)$.

By the proof of Lemma~\ref{lem:bounded-gaps}, the map
$\bar t\mapsto V(a^t)$ is a homotopy equivalence. In particular it
is an essential loop. The interpolation $V((1-s)a^t+s b^t)$ joins
it to $\bar t\mapsto V(b^t)$. The interpolated sequence depends
continuously on $(s,t)$ in the uniform metric, and increasing $t$
by one shifts it by one index.
Thus the interpolation gives a homotopy on the circle, so the
second loop is essential as well. The linear extension of $b$ is $1/(2\sqrt N)$-Lipschitz.
Since $b^{t+k}=S^k b^t$ for every $k\in\Z$, we obtain
from \eqref{eq:sequence-distance}
\[
 \GH(V(b^s),V(b^t))
 =\frac12\min_{k\in\Z}\|b^s-b^{t+k}\|_\infty
 \le\frac{1}{4\sqrt N}\min_{k\in\Z}|s-t-k|.
\]
Thus the image of the loop has diameter at most $1/(8\sqrt N)$,
which tends to zero as $N\to\infty$.
\end{proof}

\section{Unbounded gaps and contractibility}
\label{sec:unbounded-gaps}
When the gaps of $a$ are bounded, the sequences in $E_a$ representing
a given point of $\mathcal R_a$ are all the integer shifts of any one
of them. For unbounded gaps, we will show that each point of
$\mathcal R_a$ has a unique representative in $E_a$.
This allows us to contract $\mathcal R_a$
by linear interpolation. We first adapt the compression of
Section~\ref{sec:bounded-recovery} to reach this subspace.

\begin{lemma}\label{lem:unbounded-gaps}
If the gaps of a height sequence $a$ are unbounded, then
$\C{V(a)}$ is contractible.
\end{lemma}
\begin{proof}
Write $x_j=\pr_a(j)$ for each $j$ with $a_j>0$.
For $r\ge0$, let $\nu(r)$ be the smallest height of $V(a)$
exceeding $r$. A subset of $V(a)$ of diameter at most $r$
containing at least two points has all its heights at most $r$.
A point of height $\nu(r)$ lies outside this subset and is at
distance $\nu(r)$ from each of its points. Thus the separation is
at most $\nu(r)$. The root alone also satisfies this bound.

For bounded gaps, Section~\ref{sec:bounded-recovery} used
$\nu(r)\le r+G_a$, where $G_a$ was the supremum of the gaps.
Here we need a locally Lipschitz upper bound for $\nu$, which
jumps at each positive height. Set $\mu(n)=\nu(n+1)$ for
nonnegative integers $n$ and interpolate linearly. Then $\mu$ is
nondecreasing and Lipschitz on each bounded interval. On $[n,n+1]$
we have $\mu(r)\ge\nu(n+1)\ge\nu(r)$.

For $Y\in\C{V(a)}$ retain $\eta_Y=1+2\GH(Y,V(a))$ and take
$\tau_Y=\eta_Y+\mu(2\eta_Y)$ in Definition~\ref{def:cluster}.
Let $Q$ be a correspondence between $V(a)$ and $Y$ of distortion
$\delta<\eta_Y$. If a nonempty bounded proper subset $B$ of $Y$
satisfies
\begin{equation}\label{eq:unbounded-singleton}
 \sep_Y(B)>\eta_Y+\mu(\diam B+\eta_Y),
\end{equation}
then $B$ is matched with $J=Q^{-1}(B)$. By \eqref{eq:cut},
$\diam J\le\diam B+\delta$ and
$\sep_{V(a)}(J)>\mu(\diam B+\eta_Y)\ge\nu(\diam J)$.
Thus $J=\{x_j\}$ for some $j$ with $a_j>0$. Every cluster $B$
satisfies \eqref{eq:unbounded-singleton}, since $\diam B\le\eta_Y$.

If $a_j>\tau_Y+\eta_Y$, then $Q$ matches $\{x_j\}$ with $Q(x_j)$.
Its image has diameter at most $\delta$ and separation at least
$a_j-\delta>\tau_Y$, so it is a cluster.

As in Lemma~\ref{lem:cluster-structure}, the clusters are disjoint
and $A_0$ contains the image of the root. Each cluster corresponds
to a distinct $x_j$ and its separation differs from $a_j$ by at
most $\delta$. All sufficiently large $j$ occur. Thus the clusters
can again be ordered by separation, and Definition~\ref{def:compression}
gives $\Theta_s(Y)$ with endpoint isometric to $V(f_Y)$.
The proof of Lemma~\ref{lem:compression} uses only these estimates
and the bound $\tau_Y+\eta_Y$ on the heights in $Q^{-1}(A_0)$,
which also holds here. It follows that
$0\le d_Y-r_Y\le\tau_Y+2\eta_Y$, so $\Theta_s(Y)$ belongs to
$\C{V(a)}$ for every $s$ and $\Theta_1(Y)$ belongs to $\mathcal R_a$.

To prove joint continuity, fix $Z$ and take $Y$ with $\GH(Y,Z)<1/2$.
There are correspondences $R$ between $Y$ and $Z$ whose distortions
$\delta<1$ are arbitrarily close to $2\GH(Y,Z)$. For every such $R$,
$|\eta_Y-\eta_Z|\le\delta$, so the arguments of $\mu$ below are all
in $[0,2\eta_Z+4]$. Fix a Lipschitz constant $K$ for $\mu$ on
this interval and put $C=2+2K$. Then
$|\tau_Y-\tau_Z|\le(1+2K)\delta$.
By \eqref{eq:cut}, matched clusters differ in height by at most
$C\delta$.

Let $A$ be a cluster of $Y$ of height greater than $C\delta$.
Since $\sep_Y(A)>\delta$, $R$ matches $A$ with $B=R(A)$, and
\eqref{eq:cut} gives $\sep_Z(B)>\tau_Y+(1+2K)\delta\ge\tau_Z$.
Using $\diam B\le\eta_Y+\delta$ and the Lipschitz bound for $\mu$,
we obtain
\[
 \eta_Z+\mu(\diam B+\eta_Z)
 \le \eta_Y+\delta+\mu(2\eta_Y+2\delta)
 \le\tau_Y+(1+2K)\delta<\sep_Z(B).
\]
Thus $B$ satisfies \eqref{eq:unbounded-singleton} in $Z$. Choose
a correspondence between $V(a)$ and $Z$ of distortion less than
$\eta_Z$. By the argument following \eqref{eq:unbounded-singleton},
$B$ is the image of a singleton under this correspondence. Hence
$\diam B<\eta_Z$, so $B$ is a cluster. The same argument for
$R^{-1}$ uses the same $K$ and $C$, since both $2\eta_Y+2\delta$
and $2\eta_Z+2\delta$ belong to the chosen interval.

For $(x,z),(y,w)\in R$, each cluster of height greater than
$C\delta$ separating $x$ and $y$ has a match separating $z$ and $w$
whose height differs by at most $C\delta$, and conversely. Hence
$|r_Y(x,y)-r_Z(z,w)|\le C\delta$. As in the proof of
Proposition~\ref{prop:compression-equivalence}, the correspondence induced by $R$
on the metric quotients $\Theta_s(Y)$ and $\Theta_t(Z)$ has distortion
at most $(1-s+sC)\delta+(\tau_Z+2\eta_Z)|s-t|$. Since $1-s+sC\le C$,
taking half the infimum over these $R$ gives
\[
 \GH(\Theta_s(Y),\Theta_t(Z))
 \le C\GH(Y,Z)+\tfrac12(\tau_Z+2\eta_Z)|s-t|.
\]
Both coefficients depend only on $Z$. The estimate shows that the
maps descend to zero-distance classes and that the homotopy is
jointly continuous.

It remains to contract $\mathcal R_a$. Recall that the map
$V:E_a\to\mathcal R_a$ is onto (Definition~\ref{def:sequence-space}
and the discussion following it). For $k>0$ we have
$a_{j+k}-a_j\ge a_{j+1}-a_j$ for every $j$, so
$\|a-S^k a\|_\infty=\infty$. The same holds for $k<0$ by shifting
indices. For $f,g\in E_a$,
\[
 \|a-S^k a\|_\infty\le
 \|a-f\|_\infty+\|f-S^k g\|_\infty+\|g-a\|_\infty .
\]
Only $k=0$ can give a finite term in \eqref{eq:sequence-distance}.
Hence $2\GH(V(f),V(g))=\|f-g\|_\infty$, and each point of
$\mathcal R_a$ has a unique representative in $E_a$ that depends
continuously on the point. Since $E_a$ is convex, the paths
$s\mapsto V((1-s)f+sa)$ contract $\mathcal R_a$ to $V(a)$.
To contract the full cloud, first follow $\Theta$ from $Y$ to
$\Theta_1(Y)$ and then follow the path for the unique $f\in E_a$
representing $\Theta_1(Y)$.
\end{proof}

\recallresult{thm:criterion}
\begin{proof}
If the gaps are unbounded, Lemma~\ref{lem:unbounded-gaps} gives
contractibility. If they are bounded, Lemma~\ref{lem:bounded-gaps}
gives a homotopy equivalence with a circle, which is noncontractible.
\end{proof}

For example, consider the height sequence given by
$a_{2j-1}=j^2$ and $a_{2j}=j^2+1$ for $j\ge1$.
Its successive gaps alternate between $1$ and $2j$.
Thus $\C{V(a)}$ is contractible even though the gaps
do not tend to infinity.

\section{Exact Lipschitz distances from rescaling}
\label{sec:lipschitz}

\subsection{The Lipschitz pseudometric and rescaling}
A bi-Lipschitz bijection preserves essential loops and controls
both their lengths and the diameters of their images. We use these
bounds to compute the Lipschitz distance from $\C{U}$ to each of
its rescalings.

Let $M$ and $P$ be metric spaces or metric classes with at least two
points each. For a map $f:M\to P$, the Lipschitz constant is
\[
 \dil(f)=\sup_{A\ne B}\frac{d_P(f(A),f(B))}{d_M(A,B)}.
\]
When $M$ and $P$ are clouds, both metrics in this ratio are $\GH$.

\begin{definition}\label{def:lipschitz-distance}
A bijection $f:M\to P$ is \emph{bi-Lipschitz} if both $f$ and $f^{-1}$
are Lipschitz. Following \cite{mikhailov-lipschitz}, we define the
\emph{Lipschitz distance} between $M$ and $P$ by
\[
 \LG(M,P)=\inf_f\ln\max\{\dil(f),\dil(f^{-1})\},
\]
where $f$ ranges over all bi-Lipschitz bijections $M\to P$. If there
are none, we set $\LG(M,P)=+\infty$.
\end{definition}

For proper classes, we interpret $\LG(M,P)<r$ as the existence of
a class bijection whose Lipschitz constants in both directions are
less than $e^r$.

Since $\dil(f)\dil(f^{-1})\ge1$, the distance is nonnegative.
Inversion gives symmetry, and $\dil(g\circ f)\le\dil(g)\dil(f)$ gives
the triangle inequality. For a metric space or metric class $M$ and $\lambda>0$, denote
by $\lambda M$ the same set or class equipped with the metric
$\lambda d_M$. In particular, $\lambda\C{X}$ denotes the cloud
$\C{X}$ with its metric multiplied by $\lambda$, whereas
$\C{\lambda X}$ denotes the cloud of the rescaled space
$\lambda X$.

Simultaneous rescaling preserves all Lipschitz ratios, so
\begin{equation}\label{eq:L-simultaneous}
 \LG(\lambda M,\lambda P)=\LG(M,P).
\end{equation}
Formula~\eqref{eq:gh} gives
$\GH(\lambda X,\lambda Y)=\lambda\GH(X,Y)$. Thus the map from
$\C{X}$ to $\C{\lambda X}$ given by
\begin{equation}\label{eq:homothety}
 H_\lambda(Y)=\lambda Y
\end{equation}
multiplies all distances by $\lambda$ and has inverse $H_{1/\lambda}$.
The map $H_\lambda$ is therefore an isometry
from $\lambda\C{X}$ onto $\C{\lambda X}$.

\subsection{Lengths and diameters of essential loops}

\begin{definition}\label{def:essential-loop-diameter}
The \emph{systole} $\sys(M)$ is the infimum of the lengths of
essential loops in $M$. We write $\diamsys(M)$ for the analogous
infimum of the diameters of their images,
\[
 \diamsys(M)=\inf_\gamma\diam_M\gamma(S^1),
\]
where $\gamma:S^1\to M$ ranges over all essential loops. We take
the infimum of the empty set to be $+\infty$.
\end{definition}

Every loop has length at least twice the diameter of its image.
For a nonconstant loop, choose two points of $S^1$ whose images
realize the diameter. The restriction of the loop to each of the
two arcs between these points has length at least that diameter.
Thus $2\diamsys(M)\le\sys(M)$.

For the sequence with positive entries $a_j=\sqrt j$, both infima
vanish on $\C{V(a)}$. For each integer $N\ge1$, the essential loop
constructed in the proof of Corollary~\ref{cor:small-loops} is
$1/(4\sqrt N)$-Lipschitz on $[0,1]$, so its length is at most
$1/(4\sqrt N)$.

\begin{lemma}\label{lem:scaling}
Let $s$ denote either $\sys$ or $\diamsys$. For every bi-Lipschitz
bijection $f:M\to P$ we have
\begin{equation}\label{eq:loop-transport}
 \frac{s(M)}{\dil(f^{-1})}\le s(P)\le\dil(f)s(M).
\end{equation}
If $0<s(M)<\infty$, then $\LG(M,\lambda M)=|\ln\lambda|$ for every
$\lambda>0$.
\end{lemma}
\begin{proof}
If $\gamma$ is essential in $M$, then $f\circ\gamma$ is essential
in $P$, since composing any contraction of $f\circ\gamma$ with
$f^{-1}$ would contract $\gamma$. The diameter of the image grows
by a factor of at most $\dil(f)$. The same bound holds for length
by applying the Lipschitz inequality to each sum in its definition.
Taking the infimum over $\gamma$ gives the upper bound in
\eqref{eq:loop-transport}. Applying it to $f^{-1}$ gives the lower
bound. If one space admits no essential loop, neither does the other.

Rescaling preserves homotopies and multiplies both lengths and
diameters by $\lambda$. Thus $s(\lambda M)=\lambda s(M)$. When
$0<s(M)<\infty$, applying \eqref{eq:loop-transport} to any
bi-Lipschitz bijection $f:M\to\lambda M$ gives $\dil(f)\ge\lambda$
and $\dil(f^{-1})\ge1/\lambda$. The identity and its inverse attain
these bounds, proving the formula.
\end{proof}

\recallresult{thm:uniform-local}
\begin{proof}
Let $A$ be a metric class and $f:A\to\C{U}$ a continuous map.
Theorem~\ref{thm:homotopy}
gives $f\simeq\iota\circ \phase\circ f$. If $\phase(f(A))$ omits a point
of $\T$, then $\phase\circ f$ takes values in a contractible open arc.
Thus $f$ is null-homotopic. In particular, the phase image of
every essential loop is all of $\T$.

Apply this observation to the inclusion of $B_{1/4}(Y)$.
For each $Z$ in the ball,
$\rho(\phase(Z),\phase(Y))\le\GH(Z,Y)<1/4$ because $\phase$ is $1$-Lipschitz.
The antipode of $\phase(Y)$ is at distance $1/4$ from $\phase(Y)$, so the
phase image omits it. The inclusion of $B_{1/4}(Y)$ is therefore null-homotopic.

If $r>1/4$, the ball $B_r(U)$ contains $\iota(\T)$, since this
circle has diameter $1/4$ and passes through $U=\iota(\bar 0)$.
A null-homotopy of the inclusion of this ball would restrict along
$\iota$ to a null-homotopy of $\iota$. Composing with $\phase$ would
then contract $\phase\circ\iota=\id_\T$, which proves sharpness.

Since $\phase$ maps the image of each essential loop onto $\T$
and is $1$-Lipschitz, that image has diameter at least
$\diam_\rho\T=1/4$. The length of the loop is therefore at least
$1/2$. The loop $\iota$ is essential because
$\phase\circ\iota=\id_\T$. As an isometric embedding of a circle
of circumference $1/2$, it attains both bounds.
\end{proof}

In particular,
\begin{equation}\label{eq:integer-loop-diameter}
 \sys(\C{U})=\tfrac12,\qquad \diamsys(\C{U})=\tfrac14 .
\end{equation}

\subsection{Rescalings of \texorpdfstring{$\C{U}$}{the cloud of U}}
\recallresult{thm:lipschitz}
\begin{proof}
By \eqref{eq:integer-loop-diameter} and Lemma~\ref{lem:scaling},
$\LG(\C{U},\lambda\C{U})=|\ln\lambda|$. The homothety
\eqref{eq:homothety} identifies $\lambda\C{U}$ isometrically with
$\C{\lambda U}$.

For each fixed shift $k$ and all sufficiently large $j$, the
difference between the $j$th height of $U$ and the
$(j+k)$th height of $\lambda U$ is $(1-\lambda)j-\lambda k$.
For $\lambda\ne1$ its absolute value tends to infinity, so
\eqref{eq:sequence-distance} gives $\GH(U,\lambda U)=\infty$.
\end{proof}

\begin{corollary}
For all $a,b>0$,
\[
 \LG\bigl(\C{aU},\C{bU}\bigr)=|\ln(b/a)|.
\]
In particular, the Lipschitz distance between $\C{e^sU}$ and
$\C{e^tU}$ is $|s-t|$ for all $s,t\in\R$.
\end{corollary}
\begin{proof}
By \eqref{eq:L-simultaneous} and the homothety \eqref{eq:homothety},
rescaling both cloud metrics by $1/a$ reduces the assertion to
Theorem~\ref{thm:lipschitz} with $\lambda=b/a$.
\end{proof}

\section{Distinct clouds at zero Lipschitz distance}
\label{sec:logarithmic}

Recall that $W=V(w)$ has positive heights $w_j=j+\ln(1+j)$ for
$j\ge1$. The differences $w_j-j$ tend to infinity, while the
gaps $w_{j+1}-w_j=1+\ln(1+1/(j+1))$, $j\ge0$, decrease to one.

Replacing each distance $r$ in $U$ by $r+\ln(1+r)$ gives a space
isometric to $W$. The inverse transformation need not preserve
the triangle inequality. Indeed, the function $r\mapsto r+\ln(1+r)$
is strictly increasing and strictly concave on $[0,\infty)$,
so its inverse $h$ is strictly convex. Since $h(0)=0$, we have
$h(2)>2h(1)$. Thus applying $h$ to the Euclidean distances on
$\{0,1,2\}$ violates the triangle inequality. To obtain an invertible
change of metric on the whole cloud, we first separate out the
greatest pseudoultrametric below the given metric.

\subsection{The subdominant pseudoultrametric}
A pseudoultrametric is a pseudometric satisfying the strong triangle
inequality $u(x,z)\le\max\{u(x,y),u(y,z)\}$.

\begin{definition}\label{def:ultrametric-defect}
For a metric space $Y$, the \emph{subdominant pseudoultrametric} is
\[
 u_Y(x,y)=\inf_{x=y_0,\ldots,y_m=y}\;\max_{1\le i\le m}d_Y(y_{i-1},y_i),
\]
where the infimum is over finite chains in $Y$ with $m\ge1$.
The \emph{ultrametric defect} of $Y$ is
$\Delta(Y)=\sup_{x,y\in Y}\bigl(d_Y(x,y)-u_Y(x,y)\bigr)$.
\end{definition}

Concatenating chains gives the strong triangle inequality for $u_Y$,
and the one-edge chain gives $u_Y\le d_Y$. If $v\le d_Y$ is a pseudoultrametric,
then $v(x,y)$ is at most the length of the longest edge in any
chain from $x$ to $y$. Taking the infimum gives $v\le u_Y$. Thus
$u_Y$ is the greatest pseudoultrametric below $d_Y$. We also write
$u_d$ when specifying the metric $d$ on $Y$.

The pointwise estimate in the following lemma was proved in
\cite[Proposition~2.1(i)]{mikhailov-ultrametric}. The proof of
Theorem~3.1 in the same paper bounds $\Delta(Y)$ by twice the
distortion of a correspondence with an ultrametric space. The same
comparison bounds the difference of the defects of two metric spaces.

\begin{lemma}[Stability under correspondences]\label{lem:ultrametric-stability}
Let $Q\subseteq Y\times Z$ be a correspondence of distortion
$\delta<\infty$. For $(y,z),(y',z')\in Q$,
$|u_Y(y,y')-u_Z(z,z')|\le\delta$. If one space has finite defect,
then both do and $|\Delta(Y)-\Delta(Z)|\le2\delta$.
\end{lemma}
\begin{proof}
Let $y=y_0,\ldots,y_m=y'$ be a chain. Set $z_0=z$, $z_m=z'$ and
choose $z_i$ with $(y_i,z_i)\in Q$ at each intermediate vertex.
Then
\[
 \max_{1\le i\le m}d_Z(z_{i-1},z_i)
 \le \max_{1\le i\le m}d_Y(y_{i-1},y_i)+\delta .
\]
Taking the infimum over chains gives $u_Z(z,z')\le u_Y(y,y')+\delta$,
and using $Q^{-1}$ gives the reverse bound. The original distances
also differ by at most $\delta$, so the differences $d_Y-u_Y$ and
$d_Z-u_Z$ differ by at most $2\delta$ on every two matched pairs.
Both projections of $Q$ are onto. Taking suprema therefore gives
$\Delta(Y)\le\Delta(Z)+2\delta$ and $\Delta(Z)\le\Delta(Y)+2\delta$.
\end{proof}

In particular, $u_Y=d_Y$ on ultrametric spaces. More generally,
$\Delta(Y)$ is finite precisely when $\C{Y}$ contains an ultrametric
space \cite[Corollary~5.3]{mikhailov-ultrametric}. Indeed, by
Lemma~\ref{lem:ultrametric-stability}, a correspondence of distortion
$\delta<\infty$ with an ultrametric space gives $\Delta(Y)\le2\delta$.
Conversely, the projection from $Y$ onto the metric quotient of
$u_Y$ has distortion $\Delta(Y)$. Thus the spaces of finite defect
form a union of clouds, among them $\C{U}$ and $\C{W}$.

\subsection{A reversible change of metric}

We will change $u_Y$ while keeping the difference $d_Y-u_Y$ fixed.
To recover the new pseudoultrametric from the new metric, we use
the separation of a set from its complement (Definition~\ref{def:separation}).

\begin{lemma}[Chains and cuts]\label{lem:chain-cut}
For a metric $d$ on $Y$ and distinct $x,y\in Y$ we have
\[
 u_d(x,y)=\sup_{\substack{A\subseteq Y\\x\in A,\,y\notin A}}\sep_d(A).
\]
\end{lemma}
\begin{proof}
For every $A$ containing $x$ but not $y$, each chain from $x$ to $y$
crosses from $A$ to its complement. Its longest edge therefore has
length at least $\sep_d(A)$. Taking the infimum over chains gives
$u_d(x,y)\ge\sep_d(A)$. Set $r=u_d(x,y)$. If $r>0$, put
$A=\{z\in Y:u_d(x,z)<r\}$. This set contains $x$ but not $y$. For $v\in A$,
$w\notin A$ the ultrametric inequality gives
$d(v,w)\ge u_d(v,w)\ge r$, so $\sep_d(A)=r$.
If $r=0$, all the separations are zero.
\end{proof}

\begin{lemma}\label{lem:level-metric}
Let $Y$ have metric $d$ and finite defect $\Delta(Y)$, and let
$g$ be an increasing homeomorphism of $[0,\infty)$ fixing
$[0,\Delta(Y)]$ pointwise. Then
\begin{equation}\label{eq:level-change}
 \widehat d=d-u_d+g\circ u_d
\end{equation}
is a metric on $Y$ with $u_{\widehat d}=g\circ u_d$.
The defect is unchanged, and applying the same construction with
$g^{-1}$ recovers $d$.
\end{lemma}
\begin{proof}
The formula is symmetric and vanishes on the diagonal. If
$\widehat d(x,y)=0$, then both $d(x,y)-u_d(x,y)$ and
$g(u_d(x,y))$ vanish, so $d(x,y)=0$.

For three points of $Y$, the strong triangle inequality allows us
to list the three $u_d$-distances as $a,b,b$ with $a\le b$. Write
the corresponding $d$-distances as $a+\alpha,b+\beta,b+\gamma$,
where $\alpha,\beta,\gamma\in[0,\Delta(Y)]$. The new distances
are $g(a)+\alpha,g(b)+\beta,g(b)+\gamma$. When $b\le\Delta(Y)$,
they equal the original distances. Otherwise $g(b)>\Delta(Y)$,
so $g(a)+\alpha\le 2g(b)$ and the first distance is at most the
sum of the other two. The remaining triangle inequalities
amount to $|\beta-\gamma|\le g(a)+\alpha$. For $a\le\Delta(Y)$
this follows from the reverse triangle inequality for $d$, since
$g(a)=a$. For $a>\Delta(Y)$ it follows from
$|\beta-\gamma|\le\Delta(Y)<g(a)$.

It remains to identify $u_{\widehat d}$. For a nonempty proper subset
$A$ of $Y$, write $s_A=\sep_d(A)$. For every $x\in A$ and $y\notin A$,
Lemma~\ref{lem:chain-cut} gives
$s_A\le u_d(x,y)\le d(x,y)$, whence $\widehat d(x,y)\ge g(s_A)$.
Choose $x_n\in A$, $y_n\notin A$ with $d(x_n,y_n)<s_A+1/n$.
Then $u_d(x_n,y_n)\to s_A$ and
$0\le d(x_n,y_n)-u_d(x_n,y_n)<1/n$. By \eqref{eq:level-change},
$\widehat d(x_n,y_n)\to g(s_A)$, which proves
$\sep_{\widehat d}(A)=g(\sep_d(A))$. For distinct $x,y$, take the
supremum over sets $A$ containing $x$ but not $y$. Since $g$ is increasing and
continuous, Lemma~\ref{lem:chain-cut} gives
$u_{\widehat d}(x,y)=g(u_d(x,y))$. 
Thus the error $\widehat d-u_{\widehat d}$ is exactly $d-u_d$ and
the defect is unchanged. Applying \eqref{eq:level-change} with
$g^{-1}$ recovers $d$.
\end{proof}

\subsection{Bijections between the two clouds}

\recallresult{thm:logarithmic}
\begin{proof}
For positive $c,\lambda$ and a fixed integer shift $k$, the difference
between the $j$th positive height of $\lambda W$ and the $(j+k)$th
positive height of $cU$ is, for all large $j$,
\[
 (\lambda-c)j+\lambda\ln(1+j)-ck.
\]
If $c=\lambda$, the logarithm tends to infinity. Otherwise the linear
term dominates the logarithm. For each shift the difference is unbounded, so
\eqref{eq:sequence-distance} gives
\begin{equation}\label{eq:log-separation}
 \GH(cU,\lambda W)=\infty\qquad(c,\lambda>0).
\end{equation}
In particular the clouds of $U$ and $W$ are distinct.

Fix an integer $N\ge1$ and put $\phi_N(r)=\ln(1+r/N)$ for $r\ge0$.
Let $W_N=V(w^{(N)})$ have positive heights
$w^{(N)}_j=j+\phi_N(j)$. Since
$0\le w_j-w^{(N)}_j=\ln((1+j)/(1+j/N))\le\ln N$ for all $j\ge1$,
matching equal indices gives $\GH(W_N,W)\le\frac12\ln N$.
Thus $W_N$ belongs to $\C{W}$ for every $N$, while the Lipschitz
constant of the correction $\phi_N$ tends to zero, since
$\phi_N'(r)=1/(N+r)\le1/N$.

For a space $Y$ of finite defect, take
$g(r)=r+\phi_N((r-\Delta(Y))_+)$ in Lemma~\ref{lem:level-metric}.
This is an increasing homeomorphism fixing $[0,\Delta(Y)]$.
Let $F_N(Y)$ be the set $Y$ equipped with the resulting metric
\begin{equation}\label{eq:FN}
 d_{F_N(Y)}=d_Y+\phi_N\bigl((u_Y-\Delta(Y))_+\bigr).
\end{equation}
Since $u_U=d_U$ and $\Delta(U)=0$, matching equal labels gives an
isometry from $F_N(U)$ to $W_N$.

For a pair $x,y\in Y$, the quantity $r=(u_Y(x,y)-\Delta(Y))_+$
becomes $r+\phi_N(r)$ under this change, since the defect is
preserved. The function $r\mapsto r+\phi_N(r)$ maps $[0,\infty)$
bijectively onto itself. Hence $\psi_N$ is uniquely determined by
$\psi_N(r+\phi_N(r))=\phi_N(r)$ for $r\ge0$. The inverse change
of metric is
\[
 d_{F_N^{-1}(Y)}=d_Y-\psi_N\bigl((u_Y-\Delta(Y))_+\bigr).
\]
Differentiating the defining identity for $\psi_N$ gives
\[
 \psi_N'(r+\phi_N(r))=\frac{\phi_N'(r)}{1+\phi_N'(r)}
 =\frac1{N+r+1}\le\frac1{N+1}.
\]

Let $Q$ be a correspondence of finite distortion $\delta$ between
spaces $Y,Z$ of finite defect, and take $(y,z),(y',z')\in Q$.
Put $r=(u_Y(y,y')-\Delta(Y))_+$ and
$r'=(u_Z(z,z')-\Delta(Z))_+$. Then
\[
 |r-r'|\le |u_Y(y,y')-u_Z(z,z')|+|\Delta(Y)-\Delta(Z)|\le3\delta
\]
by Lemma~\ref{lem:ultrametric-stability}. In \eqref{eq:FN} the
original distances on these pairs differ by at most $\delta$, and their
corrections differ by at most $3\delta/N$. Thus the same relation $Q$
has distortion at most $(1+3/N)\delta$ between $F_N(Y)$ and $F_N(Z)$.
For the inverse the correction is $-\psi_N$ and the bound is
$(1+3/(N+1))\delta$. Taking half the infimum over $Q$ gives the
corresponding GH estimates. In particular both maps descend to
zero-distance classes, and each preserves finite GH distance.

Since $F_N(U)$ is isometric to $W_N$, the forward map sends
$\C{U}$ into $\C{W_N}=\C{W}$. The inverse map sends $\C{W_N}$
into $\C{U}$ by the same argument. The restrictions are therefore
inverse bijections.
The two GH estimates give
\begin{equation}\label{eq:log-lipschitz}
 \dil(F_N)\le1+\frac3N,\qquad \dil(F_N^{-1})\le1+\frac3{N+1}.
\end{equation}
Consequently $0\le\LG(\C{U},\C{W})\le\ln(1+3/N)$ for every $N$.
Letting $N\to\infty$ proves the zero-distance assertion.
\end{proof}
\begin{corollary}\label{cor:log-model-type}
Every finite Lipschitz distance is attained by two clouds
unrelated by rescaling.
\end{corollary}
\begin{proof}
By Theorems~\ref{thm:lipschitz} and~\ref{thm:logarithmic},
\[
 \LG(\C{\lambda U},\C{W})
 =\LG(\C{\lambda U},\C{U})=|\ln\lambda|
 \qquad(\lambda>0).
\]
If $Y\in\C{\lambda U}$ and $c>0$, then
$\C{cY}=\C{c\lambda U}\ne\C{W}$ by rescaling and~\eqref{eq:log-separation}.
\end{proof}

The homeomorphism $F_1$ also gives the homotopy type of a circle
for $\C{W}$. For $s=\sys$ or $s=\diamsys$, estimates
\eqref{eq:loop-transport} and \eqref{eq:log-lipschitz} give
\[
 \frac{s(\C{U})}{1+3/(N+1)}
 \le s(\C{W})\le(1+3/N)s(\C{U}).
\]
Letting $N\to\infty$ and using \eqref{eq:integer-loop-diameter},
we obtain $\sys(\C{W})=1/2$ and $\diamsys(\C{W})=1/4$.

\begin{question}
Is the Gromov--Hausdorff distance between the clouds $\C{U}$
and $\C{W}$ equal to zero? Are these clouds isometric?
\end{question}

\section*{Acknowledgements}
Our work builds on the study of Gromov--Hausdorff clouds by
S.~A.~Bogatyi and A.~A.~Tuzhilin and of set-filtered classes
by S.~I.~Borzov, A.~O.~Ivanov, and A.~A.~Tuzhilin.

We thank A.~O.~Ivanov, A.~A.~Tuzhilin, and the other participants
of the seminar ``Theory of Extremal Networks'' at Lomonosov
Moscow State University for fruitful discussions.

\section*{AI usage statement}
OpenAI ChatGPT was used to assist with developing and checking
mathematical arguments, drafting and reorganizing the exposition,
checking references, and preparing the \LaTeX{} source of this
manuscript.

\end{document}